\documentclass[11pt]{article}
\usepackage[a4paper,margin=26mm]{geometry}
\usepackage[T1]{fontenc}\usepackage{lmodern,microtype}
\usepackage{mathrsfs,xcolor}
\usepackage{tikz,float}
\usetikzlibrary{arrows.meta,positioning,calc,patterns}
\usepackage{amsmath,amssymb,amsthm,mathtools,booktabs,longtable,enumitem}
\numberwithin{equation}{section}
\usepackage[numbers,sort&compress]{natbib}
\usepackage[colorlinks=true,linkcolor=blue,urlcolor=blue,citecolor=blue]{hyperref}
\newtheorem{theorem}{Theorem}[section]\newtheorem{proposition}[theorem]{Proposition}
\newtheorem{lemma}[theorem]{Lemma}\newtheorem{corollary}[theorem]{Corollary}
\theoremstyle{definition}\newtheorem{definition}[theorem]{Definition}
\newtheorem{remark}[theorem]{Remark}\newtheorem{example}[theorem]{Example}
\newcommand{\Z}{\mathbb Z}
\newcommand{\R}{\mathbb R}\newcommand{\Q}{\mathbb Q}\newcommand{\C}{\mathbb C}
\newcommand{\Hdg}{\operatorname{Hdg}}\newcommand{\Tr}{\operatorname{Tr}}
\newcommand{\vol}{\operatorname{vol}}\newcommand{\cl}{\operatorname{cl}}
\newcommand{\id}{\operatorname{id}}\newcommand{\Hom}{\operatorname{Hom}}
\newcommand{\ip}[2]{\langle #1,#2\rangle}
\title{Green--Poisson Reconstruction and Hypersurface\\
Recursion for Dirac Laplacians}
\author{Simone Farinelli}
\date{28 October 2026\quad Version 0.14}
\hypersetup{pdftitle={Green-Poisson Reconstruction and Hypersurface Recursion for Dirac Laplacians},pdfauthor={Simone Farinelli}}
\begin{document}\maketitle
\begin{abstract}
We study reconstruction of sections of Hermitian Dirac bundles through finite
chains of hypersurfaces. For the invertible full Dirichlet realization of the
Dirac Laplacian, the Green--Poisson formula separates boundary data from an
interior source. We establish a composition formula that retains the sources
at every level and specifies the Banach spaces and assembly maps required
for its use. The induced Clifford connection, the multiplicity of restricted
modules, and the interface conditions are treated explicitly. A transmission
formula explains the difference between partitioning one global Green
integral and using independent Dirichlet inverses on the pieces. A cylinder
and a product neighborhood of a complex hypersurface provide exact two-step
examples with nonzero intermediate sources. We also give a global
source-corrected lift on a normal disk bundle and explain the obstruction
to choosing a real diameter in a nontrivial normal bundle. The general
composition theorem is conditional on a realized chain; the product example
has bounded transfers on its specified finite-dimensional spaces.
\end{abstract}
\setcounter{tocdepth}{1}
\begingroup
\small
\tableofcontents
\endgroup
\clearpage

\section{Introduction}
One motivation for this work is the Hodge conjecture, which relates
the topology of a smooth complex projective variety to its algebraic
subvarieties. For such a variety $X$ of complex dimension $n$, its
rational Hodge classes of degree $2p$, $0\le p\le n$, form the space
\[
\Hdg^p(X,\Q)=H^{2p}(X,\Q)\cap H^{p,p}(X),
\]
where the intersection is taken inside $H^{2p}(X,\C)$ and
$H^{p,p}(X)$ is the corresponding Hodge summand. The conjecture
asserts that each such class is a finite rational linear combination
of cycle classes $\cl(Z)$ of closed algebraic subvarieties of complex
codimension $p$; these subvarieties may be singular. Here $\cl(Z)$
denotes the Poincar\'e dual cohomology class of the cycle. We refer
to Deligne~\cite[Section 1]{Deligne2006} for the precise statement
and to Voisin~\cite{Voisin2002HodgeI} for the Hodge-theoretic background.

After a K\"ahler metric has been chosen, Hodge theory identifies these
classes with their harmonic $(p,p)$ representatives. This supplies
an analytic starting point for the Dirac--Dolbeault approach proposed
in~\cite{Farinelli2024}. With the fixed-$p$ twist specified in
Example~\ref{dolbeaultdata}, the square of
$\sqrt2(\bar\partial+\bar\partial^*)$ is the Hodge Laplacian.
The proposed programme seeks to relate harmonic representatives and
their pairings to geometric data through boundary representations
and dimension-changing constructions. To implement that idea one
must first determine exactly which analytic reconstruction identities
survive restriction and iteration.

An elliptic boundary representation reconstructs an interior section
from boundary values and an interior source. Repeating such a
representation on successively lower-dimensional manifolds requires
compatible induced Clifford modules, well-posed realizations of the
operators, and assembly maps supplying complete boundary traces.
Restriction need not preserve harmonicity. Accordingly, a recursive
formula must retain the resulting interior sources and must account
for the transmission data at artificial interfaces. Pairing two real
steps is relevant to a proposed complex-dimensional construction,
but its geometric realization and complex structure require their
own verification.

This paper gives a self-contained analytic formulation of that
reconstruction problem. The Green--Poisson representation in
Theorem~\ref{poisson}, with its regularized proof in
Appendix~\ref{appendix:poisson}, is the starting point.
Theorem~\ref{induced} gives the compatible hypersurface Clifford
connection. Theorem~\ref{recursion} proves the composition formula,
including every interior Green term, for an admissible realized chain.
Theorems~\ref{transmission} and~\ref{globalcut}, together with
Proposition~\ref{interfacecorrection}, distinguish a partition of
one global Green integral from reconstruction with independent
piecewise Dirichlet inverses. The cylinder and
Proposition~\ref{productchain} give exact two-step examples; the
latter ends on a complex hypersurface in a product neighborhood.

The analytic background is classical. Dirac bundles and the
Bochner--Weitzenb\"ock description of their squares are treated by
Lawson and Michelsohn~\cite[Chapter II]{LawsonMichelsohn1989},
Boo\ss-Bavnbek and Wojciechowski~\cite[pp.~10--28]{BoWo93}, and
Gilkey~\cite{Gilkey1995,Gilkey2004}. For elliptic realizations,
traces, Poisson operators and Green operators we use Grubb's
boundary calculus~\cite[Sections 1.3--1.6]{Grubb1996}, its account
in~\cite[Chapters 4 and 9--11]{Grubb2009}, and
Taylor~\cite{Taylor1996}. First-order boundary projectors, including
Calder\'on and Atiyah--Patodi--Singer projectors, concern a different
realization problem; see~\cite{BoWo93,BaerBallmann2012,BaerBallmann2016,Gi93}.
The present analysis uses the second-order full Dirichlet problem.
The Green--Poisson formula, the hypersurface formula and the
underlying elliptic estimates are classical. We organize their
simultaneous use with explicit source, module and interface
compatibility and examine the consequences in exact models.

The work is organized as a two-paper programme. The present article,
Paper A1, develops the analytic reconstruction framework. Paper B1,
under development, concerns the further nonlinear existence and
admissibility questions, together with the identification of
geometric cycle classes required by the proposed Hodge application.
All analytic assertions used in A1 are proved here or taken from
the cited published literature. The composition theorem assumes
a realized chain; it does not construct one on an arbitrary manifold.
The complex product example has finite-dimensional transfer spaces.
Unrestricted Sobolev continuation and realization of a prescribed
Hodge class remain additional requirements of the programme.

Sections~\ref{sec:realizations}--\ref{sec:poisson} establish the
one-stage analytic framework. Section~\ref{sec:recursion} proves
the composition theorem, and Section~\ref{sec:examples} gives its
examples. Sections~\ref{interfaces} and~\ref{families} treat
interfaces and fixed-domain differentiation.
Section~\ref{sec:normal} addresses nontrivial normal bundles,
Section~\ref{sec:scope} records the geometric scope of the results,
and Section~\ref{sec:conclusions} concludes the paper.

\section{Dirac data and elliptic realizations}\label{sec:realizations}
All manifolds and bundle coefficients are smooth. A boundary is smooth
and has no corners unless explicitly stated otherwise. Sobolev spaces
are the $L^2$ spaces of sections, defined using a finite atlas and smooth
bundle trivializations; the equivalent norm obtained from a smooth
connection may also be used. We write $\Tr$ for the value trace and
$H^1_0$ for the closure of compactly supported interior sections in $H^1$.
Our Hermitian products are linear in the first argument.

\begin{definition}[Dirac bundle and Dirichlet realization]\label{diracdata}
Let $(M,g)$ be a compact Riemannian manifold with boundary, and let
$(V,h)$ be a finite-rank Hermitian bundle. A Dirac bundle consists of
a Hermitian connection $\nabla$ and a real-linear Clifford action
$c:TM\to\operatorname{End}(V)$ satisfying
\[
c(v)c(w)+c(w)c(v)=-2g(v,w)\id,\qquad c(v)^*=-c(v),
\]
\[
\nabla_X(c(Z)u)=c(\nabla^M_X Z)u+c(Z)\nabla_Xu.
\]
Its Dirac operator and Dirac Laplacian are
\[
Q=\sum_{a=1}^{\dim M}c(e_a)\nabla_{e_a},\qquad P=Q^2,
\]
where $(e_a)$ is any local orthonormal frame. We use the inward unit
normal $\nu$. The full Dirichlet realization of the \emph{second-order}
expression $P$ on $L^2(M,V)$ has domain
\[
D(P_D)=H^2(M,V)\cap H^1_0(M,V).
\]
Whenever its inverse is used we assume
\begin{equation}\label{inv}0\notin\sigma(P_D).\end{equation}
This realization is not defined as the square of a first-order
operator with an unspecified boundary projector.
\end{definition}

\begin{lemma}[Green identities]\label{greenidentities}
For smooth sections $u,v$,
\begin{align}
\int_M\bigl(\ip{Qu}{v}-\ip{u}{Qv}\bigr)
 &=-\int_{\partial M}\ip{c(\nu)u}{v},\label{greenfirst}\\
\int_M\bigl(\ip{Pu}{v}-\ip{u}{Pv}\bigr)
 &=-\int_{\partial M}\bigl(\ip{c(\nu)Qu}{v}
                 +\ip{c(\nu)u}{Qv}\bigr).\label{greensecond}
\end{align}
The measures are the Riemannian measures on the indicated manifolds.
For $u\in H^2\cap H^1_0$ one has $(P_Du,u)_{L^2}=\|Qu\|_{L^2}^2$.
\end{lemma}
\begin{proof}
Apply the divergence theorem to the vector field whose pairing with a
real tangent vector $X$ is $\ip{c(X)u}{v}$. The compatibility of
$\nabla$, the skew-adjointness of $c(X)$, and the outward normal
$-\nu$ give~\eqref{greenfirst}. Apply that identity to $(Qu,v)$ and
$(u,Qv)$ and add to obtain~\eqref{greensecond}. Applying
\eqref{greenfirst} to $(Qu,u)$ with $\Tr u=0$ gives the energy
identity. Approximation and the Sobolev trace theorem extend it to
the stated domain. These are the standard bundle Green identities;
compare~\cite[Section 1.3]{Grubb1996} and~\cite{BoWo93}.
\end{proof}

\begin{proposition}[Dirichlet solution operators]\label{elliptic}
The operator $P_D$ is self-adjoint, nonnegative, elliptic, and has
compact resolvent. Under~\eqref{inv}, let $\mathcal G=P_D^{-1}$.
For every real $s\ge2$ there are bounded operators
\[
\mathcal G:H^{s-2}(M,V)\longrightarrow H^s(M,V)\cap H^1_0(M,V),
\]
\[
\mathcal P:H^{s-1/2}(\partial M,V|_{\partial M})
                         \longrightarrow H^s(M,V)
\]
such that $P\mathcal Gf=f$, $P\mathcal P g=0$, and
$\Tr\mathcal P g=g$. The map
\[
(P,\Tr):H^s(M,V)\longrightarrow
 H^{s-2}(M,V)\oplus H^{s-1/2}(\partial M,V|_{\partial M})
\]
is an isomorphism with inverse $(f,g)\mapsto\mathcal Gf+\mathcal P g$.
In particular,
\begin{equation}\label{dirichletestimate}
\|\mathcal Gf\|_{H^s}+\|\mathcal P g\|_{H^s}
 \le C_s\bigl(\|f\|_{H^{s-2}}+\|g\|_{H^{s-1/2}}\bigr).
\end{equation}
\end{proposition}
\begin{proof}
The Bochner--Weitzenb\"ock formula writes $P=\nabla^*\nabla+\mathcal R$
with a smooth Hermitian endomorphism $\mathcal R$; see
\cite[Chapter II]{LawsonMichelsohn1989}, \cite[pp.~26--28]{BoWo93},
and~\cite{Gilkey1995,Gilkey2004}. On $H^1_0$, the form
$\|Qu\|_{L^2}^2$, after adding a sufficiently large multiple of
$\|u\|_{L^2}^2$, is equivalent to the $H^1$ norm. Its self-adjoint
realization has domain $H^2\cap H^1_0$ by smooth Dirichlet boundary
regularity. The compact embedding $H^1_0\hookrightarrow L^2$ gives
compact resolvent; Lemma~\ref{greenidentities} gives nonnegativity.
These facts and the estimate
\[
\|u\|_{H^s}\le C_s\bigl(\|Pu\|_{H^{s-2}}+\|u\|_{L^2}\bigr),
\qquad \Tr u=0,
\]
are the classical elliptic Dirichlet theory
\cite[Chapters 4 and 9--11]{Grubb2009}; see
also~\cite[Sections 1.4--1.6]{Grubb1996} and~\cite{Taylor1996}.
The estimate holds on integer scales and extends to real $s\ge2$
by the standard elliptic Sobolev regularity theorem.
Assumption~\eqref{inv} bounds the $L^2$ inverse and hence gives the
asserted bound for $\mathcal G$. Choose a bounded right inverse
$E_s$ of trace. Set
\[
\mathcal P g=E_sg-\mathcal G(PE_sg).
\]
This has the required equation and trace and satisfies
\eqref{dirichletestimate}. If two extensions are chosen, their
difference belongs to the zero-trace domain and is removed by
$\mathcal G P$; thus $\mathcal P$ is independent of $E_s$.
Uniqueness follows from~\eqref{inv}, proving the isomorphism.
\end{proof}

\begin{proposition}[An invertibility certificate]\label{ucpcertificate}
Suppose every connected component of $M$ meets its boundary. Assume $Q$ extends
as a smooth Dirac-type operator across that boundary and the extension has weak
unique continuation: a distributional solution of $Qv=0$ which vanishes on a nonempty
open set vanishes on its connected component. Then $\ker P_D=0$, and the
self-adjoint elliptic Dirichlet realization $P_D$ is invertible.
\end{proposition}
\begin{proof}
Elliptic regularity makes a kernel element $u$ smooth. The Green identity and
$\Tr u=0$ give $(P_Du,u)=\|Qu\|^2$, hence $Qu=0$. Extend $u$ by zero across
the boundary. Its zero trace ensures that its first distributional derivatives
have no boundary delta term, so the extension solves $Qv=0$ and vanishes on an
exterior collar. Unique continuation gives $u=0$ on every component. The
self-adjoint elliptic Dirichlet operator has compact resolvent; absence of zero
from its kernel now excludes zero from its spectrum.
\end{proof}
\begin{remark}[First-order boundary conditions]
The continuation hypothesis in Proposition~\ref{ucpcertificate} is
an explicit sufficient condition for~\eqref{inv}. Unique continuation
for Dirac operators is treated in~\cite[pp.~43--49]{BoWo93}. Compact
resolvent alone does not exclude a zero eigenspace. Full bundle
Dirichlet data for $Q^2$ also differ from the absolute or relative
de Rham conditions and from elliptic boundary projectors for $Q$;
for these other realizations see~\cite{Gi93,BaerBallmann2012,BaerBallmann2016}.
The Green functions for first-order local boundary problems in
\cite{Ra11} do not replace the second-order inverse used here.
\end{remark}

\begin{example}[Dolbeault--Dirac data]\label{dolbeaultdata}
On a K\"ahler manifold the Dolbeault--Dirac operator is
\[
Q=\sqrt2(\bar\partial+\bar\partial^*),\qquad
P=2\Box_{\bar\partial},\qquad
\Box_{\bar\partial}=\bar\partial\bar\partial^*
                         +\bar\partial^*\bar\partial.
\]
For $(0,q)$-forms the bundle is $\Lambda^{0,*}T^*M$. For fixed $p$
one instead uses $\Lambda^{p,0}T^*M\otimes\Lambda^{0,*}T^*M$,
with its induced Hermitian connection; the untwisted $(0,*)$
bundle does not contain every $(p,q)$-form. The K\"ahler identities
give $2\Box_{\bar\partial}=\Delta_d$ on ordinary complex forms.
These constructions are described in~\cite[Chapter II]{LawsonMichelsohn1989},
\cite{Gilkey1995} and~\cite{Huybrechts2005}. Every later identification
with an intrinsic form bundle must respect its connection and grading.
\end{example}

\section{Induced hypersurface Dirac bundles}\label{hypersurface}
Let $Y\subset M$ be a smooth two-sided hypersurface with unit normal $\nu$ and shape operator $A(X)=-\nabla^M_X\nu$. The construction uses real hypersurfaces; no complex structure on $Y$ is assumed. Compatibility with the induced Clifford action requires the following connection correction.

\begin{theorem}[Hypersurface Dirac bundle]\label{induced}
On $V|_Y$ define, for $X\in TY$,
\begin{equation}\label{induceddata}
 c_Y(X)=-c(\nu)c(X),\qquad
 \nabla^Y_X=\nabla^V_X+\tfrac12c(\nu)c(AX).
\end{equation}
Then $(V|_Y,h|_Y,\nabla^Y,c_Y)$ is a Dirac bundle over $Y$. If $Q_Y=\sum_{a=1}^{\dim Y}c_Y(e_a)\nabla^Y_{e_a}$, then, for an ambient smooth extension $u$,
\begin{equation}\label{gaussdirac}
 Q_Y(u|_Y)=\left(-c(\nu)Qu-\nabla^V_\nu u+
                  \tfrac12\operatorname{tr}(A)u\right)\big|_Y.
\end{equation}
The right side is independent of the extension.
\end{theorem}
\begin{proof}
Clifford anticommutation gives $c_Y(X)^2=-|X|^2$ and $c_Y(X)^*=-c_Y(X)$. The correction in \eqref{induceddata} is skew-adjoint. With $B_X=\tfrac12c(\nu)c(AX)$, the Weingarten and Gauss formulas give
\[
 \nabla^V_X(c_Y(Z))-c_Y(\nabla^{TY}_XZ)
   =c(AX)c(Z)+\langle AX,Z\rangle,
\]
and $[B_X,c_Y(Z)]$ is the negative of this expression. Thus the Clifford connection identity holds. Expand $Q_Y$ using \eqref{induceddata}; the zeroth-order sum is
$-\tfrac12\sum_a c(e_a)c(Ae_a)=\tfrac12\operatorname{tr}(A)$.
The remaining tangential sum is $-c(\nu)Q-\nabla^V_\nu$, proving \eqref{gaussdirac}.
\end{proof}

This convention agrees with the spinorial Gauss formula in \cite[Section 2, (6)--(9)]{HijaziMontielZhang2001}; the argument above applies directly to a general Clifford module. The resulting bundle is the \emph{restricted} module. Identifying it with an intrinsic spinor, de Rham or Dolbeault module is an additional theorem, including any parity and multiplicity factors. In particular an odd real-dimensional hypersurface does not acquire a Dolbeault complex merely by restriction. For the de Rham bundle there is a vector-bundle splitting
\[
 (\Lambda^*T^*M)|_Y\simeq\Lambda^*T^*Y\oplus
                       \nu^*\wedge\Lambda^*T^*Y;
\]
it is not a rank-preserving identification with only one intrinsic exterior bundle.

\subsection{Restricted modules and intrinsic multiplicities}
\begin{proposition}[Rank and projection tests]\label{ranktest}
For a real hypersurface $Y$ of an $m$-manifold, the restricted exterior bundle
has rank $2^m$, while $\Lambda^*T^*Y$ has rank $2^{m-1}$. Tangential projection
from the former to the latter is not an intertwiner for the action
$c_Y(X)=-c(\nu)c(X)$ and the standard intrinsic de Rham action.
For a complex hypersurface $H$ of a complex $n$-manifold,
$(\Lambda^{0,*}T^*X)|_H$ has rank $2^n$, whereas
$\Lambda^{0,*}T^*H$ has rank $2^{n-1}$.
\end{proposition}
\begin{proof}
The real orthogonal splitting is
$\Lambda^*T^*M|_Y=\Lambda^*T^*Y\oplus\nu^*\wedge\Lambda^*T^*Y$.
For a tangent unit vector $X$, the ambient de Rham action is
$c(X)=X^*\wedge-\iota_X$. Thus $c_Y(X)1=-\nu^*\wedge X^*$ has zero
tangential projection, whereas intrinsic multiplication sends $1$ to $X^*$.
This disproves the asserted intertwining on the whole restricted module.
In the complex case the Hermitian tangential-normal splitting gives the
graded vector-bundle decomposition
\[
 (\Lambda^{0,*}T^*X)|_H\simeq
 \Lambda^{0,*}T^*H\otimes\Lambda^{0,*}(N^*_{H/X}),
\]
whose normal factor has rank two. This proves the rank statements; it is
not an operator-identification theorem.
\end{proof}
Thus an intrinsic realization requires a specified summand, quotient or
multiplicity identification, together with connection and operator
compatibility. The real hypersurface formula is classical; compare
\cite{Bures1993,HijaziMontielZhang2001}.

\begin{lemma}[Flat tangential squares]\label{flatsquare}
In a flat trivial Dirac bundle with constant Clifford matrices, successive
coordinate hyperplanes inherit constant Clifford actions by
Theorem \ref{induced}. At each level the induced operator has square equal
to minus the sum of the remaining coordinate second derivatives, acting
componentwise on the full restricted bundle.
\end{lemma}
\begin{proof}
Every coordinate hyperplane is totally geodesic, so the connection correction
vanishes. Its induced Clifford matrices are constant and satisfy
$c_a c_b+c_b c_a=-2\delta_{ab}$. Squaring $\sum c_a\partial_a$ cancels
all mixed derivatives and yields $-\sum\partial_a^2$. Induction proves the
claim at every coordinate level.
\end{proof}
This supplies an operator check in the flat model, not a canonical reduction
to one intrinsic Dolbeault bundle. The rank does not fall merely because
the base dimension falls.

\section{Green--Poisson reconstruction}\label{sec:poisson}
\begin{definition}[Right-acting Dirichlet Green kernel]\label{rightkernel}
Under \eqref{inv}, let $\mathcal G=P_D^{-1}$. For an interior source point $x\in M^\circ$, its right-acting kernel is
\[
G_x(y)\in\Hom(V_x,V_y),\qquad y\in M\setminus\{x\}.
\]
It is a section of $\pi_2^*V\otimes\pi_1^*V^*$ over $(M\times M)\setminus\Delta$, with $\pi_1(x,y)=x$ and $\pi_2(x,y)=y$. It is smooth off the diagonal and understood distributionally across it. For every $\xi\in V_x$,
\begin{equation}\label{greenproblem}
P_y(G_x(\cdot)\xi)=\delta_x\xi,\qquad
\Tr_{y\in\partial M}(G_x(y)\xi)=0.
\end{equation}
Here $\delta_x\xi$ is the $V$-valued point mass at $x$; in particular, for a smooth test section $\phi$ with zero boundary trace,
\begin{equation}\label{weakgreen}
\int_M\ip{G_x(y)\xi}{P\phi(y)}\,d\vol_g(y)=\ip{\xi}{\phi(x)}.
\end{equation}
The identity on the diagonal in \eqref{greenproblem} is a distribution; there is no canonical off-diagonal identity map from $V_x$ to $V_y$. The adjoint kernel $G_x(y)^*:V_y\to V_x$ is the alternative convention used for the integral operator. The kernel of $\mathcal G$ acts by $\mathcal G f(y)=\int_M G_x(y)f(x)\,d\vol_g(x)$. Self-adjointness gives $G_x(y)^*=G_y(x)$ off the diagonal.
\end{definition}

Define the right-acting boundary kernel and its fibre adjoint by
\[
 A_x(y)=-c(\nu_y)Q_yG_x(y):V_x\longrightarrow V_y,
 \qquad K(x,y)=A_x(y)^*:V_y\longrightarrow V_x.
\]
The adjoint is essential because the operator acting on boundary values
must map to the evaluation fibre $V_x$. All kernel compositions below
use these displayed fibre directions. The distributional and
off-diagonal descriptions follow from the elliptic Green construction;
see~\cite{Grubb1996,Grubb2009,Seeley1966}.

\begin{theorem}[Poisson representation]\label{poisson}
For an interior point $x\in M^\circ$ and a smooth section $u$ on $M$ satisfying $Pu=0$,
\begin{align}
 \ip{\xi}{u(x)}&=\int_{\partial M}\ip{A_x(y)\xi}{u(y)}\,d\vol_{\partial M}(y),\label{pairing}\\
 u(x)&=\int_{\partial M}K(x,y)u(y)\,d\vol_{\partial M}(y).\label{vector}
\end{align}
Boundary evaluation of this kernel formula is understood only through its trace or limiting interpretation. Let $\mathcal P f$ denote the solution of $Pu=0$, $\Tr u=f$. For smooth $f$ it is smooth up to the boundary. For $s\ge2$ it extends boundedly from $H^{s-1/2}(\partial M)$ to $H^s(M)$, with trace $f$.
\end{theorem}
\begin{proof}
Appendix~\ref{appendix:poisson} proves~\eqref{pairing} by regularizing
the point source before applying Green's identity. Taking the fibre
adjoint and using nondegeneracy of $h$ gives~\eqref{vector}.
Proposition~\ref{elliptic} supplies the Poisson operator and its
Sobolev bound. This is the conormal Poisson representation of the
second-order elliptic Dirichlet problem; compare~\cite{Grubb1996,Grubb2009}.
\end{proof}

\begin{proposition}[Boundary trace of the Poisson representation]\label{poissontrace}
Let $f\in C^\infty(\partial M,V|_{\partial M})$ and $u=\mathcal P f$. Then $\Tr u=f$. In particular, for $z\in\partial M$,
\[
\lim_{x\to z,\ x\in M^\circ}\int_{\partial M}K(x,y)f(y)\,d\vol_{\partial M}(y)=f(z),
\]
with the limit interpreted through the smooth Dirichlet solution; at finite Sobolev regularity the assertion is a trace identity, not a pointwise limit. No separate boundary jump term is added to the interior Poisson formula.
\end{proposition}
\begin{proof}
The representation theorem identifies the displayed integral with $\mathcal P f$ at interior points. The construction $\mathcal P f=Ef-\mathcal G(PEf)$ has trace $f$, and smooth Dirichlet regularity extends it to the boundary. The assertion follows from its continuity. For Sobolev data use the trace theorem and the stated boundedness of $\mathcal P$.
\end{proof}

\begin{corollary}[Integrated Green--Poisson identity]\label{zetacorollary}
For smooth $\psi$ and every smooth $P$-harmonic $u$, let
\[
\zeta_\psi(y):=\int_M G_x(y)\psi(x)\,d\vol_g(x).
\]
Then
\begin{equation}\label{zetapairing}
\int_M\ip{\psi(x)}{u(x)}\,d\vol_g(x)
=-\int_{\partial M}\ip{c(\nu_y)Q_y\zeta_\psi(y)}{u(y)}\,d\vol_{\partial M}(y).
\end{equation}
\end{corollary}
\begin{proof}
The kernel convention gives $\zeta_\psi=\mathcal G\psi$. It is smooth,
has zero boundary trace, and satisfies $P\zeta_\psi=\psi$.
Apply~\eqref{greensecond} to $(\zeta_\psi,u)$; its second boundary
term and its second volume term vanish. This proves~\eqref{zetapairing}
without an interchange involving the singular kernel.
\end{proof}

\begin{proposition}[Source-corrected identity]\label{source}
Every smooth section $u$ satisfies
\begin{equation}\label{sourceeq}u=\mathcal P\Tr u+\mathcal G(Pu).\end{equation}
\end{proposition}
\begin{proof}
Subtract the right side from $u$. The difference has zero trace and zero image under $P$, hence vanishes by \eqref{inv}.
\end{proof}

\begin{example}[A boundary-only formula needs harmonicity]\label{compacttest}
Choose a nonzero $u\in C_c^\infty(M^\circ,V)$. Both $u$ and all of its
derivatives vanish on $\partial M$, so any formula involving only its
boundary data has zero right-hand side and cannot reproduce $u$.
Indeed $Pu$ cannot vanish under the invertible Dirichlet realization:
\eqref{sourceeq} gives $u=\mathcal G(Pu)$. Thus the Poisson boundary
formula applies to $Pu=0$, whereas an arbitrary section requires the
interior Green source. This elementary test also rules out removing
the volume term by a mere exchange of the two kernel variables.
\end{example}

\begin{remark}
For a section $v$ vanishing on the boundary its tangential covariant derivatives vanish there. Thus $Qv=c(\nu)\nabla_\nu v$ and $-c(\nu)Qv=\nabla_\nu v$. This identifies the conormal Poisson formula. A Dirichlet Poisson
trace is not a Calder\'on projector for the first-order equation
$Qu=0$; the latter is discussed in~\cite[pp.~67--104]{BoWo93}
and~\cite{BaerBallmann2012}.
\end{remark}

\subsection{The Green corrector and its residual}
\begin{proposition}[Parametrix correction]\label{corrector}
The identity $G=E-H$ is valid if $E_x\xi$ is an exact fundamental section and $H$ solves the homogeneous Dirichlet extension of its boundary values. A local parametrix need not be exact. More generally, if
\[
 P(E_x\xi)=\delta_x\xi+r_x\xi
\]
with $r_x\xi$ smooth and $E_x\xi$ smooth near the boundary, then
\begin{equation}\label{parametrix}
 G_x\xi=E_x\xi-\mathcal P\Tr(E_x\xi)-\mathcal G(r_x\xi).
\end{equation}
\end{proposition}
\begin{proof}
The right side has zero trace and its image under $P$ is $\delta_x\xi$; uniqueness identifies it with the Dirichlet kernel.
\end{proof}
This is a consistency identity after the inverse has been established. On a closed component a global exact fundamental kernel cannot simply be assumed in the presence of zero modes. These distinctions matter for decomposition independence.

\section{Realized dimension-lowering chains}\label{sec:recursion}
We now separate geometric realization from the composition calculation.

\begin{definition}[Admissible realized chain]\label{chain}
For $j=0,\ldots,r-1$, let $(M_j,V_j,P_j)$ have the Dirichlet Poisson and Green operators $\mathcal P_j,\mathcal G_j$ above. Let $M_r$ carry terminal data and choose their Banach space $\mathscr X_r$. For $0\le j<r$, specify Banach spaces $\mathscr X_j\subset H^{s_j}(M_j,V_j)$, $s_j\ge2$, source spaces $\mathscr Y_j\subset H^{s_j-2}(M_j,V_j)$, and bounded maps
\[
 I_j:\mathscr X_{j+1}\longrightarrow H^{s_j-1/2}(\partial M_j,V_j).
\]
Require $E_j:=\mathcal P_j I_j:\mathscr X_{j+1}\to\mathscr X_j$ and $\mathcal G_j:\mathscr Y_j\to\mathscr X_j$ to be bounded. A compatible tuple has $\Tr_j u_j=I_j u_{j+1}$ and $h_j:=P_j u_j\in\mathscr Y_j$. Norms on the subspaces are specified as part of the data. Terminal spaces can be finite-dimensional, including data on a zero-dimensional manifold.
\end{definition}
The subspaces are essential when cutting a closed boundary into pieces. Piecewise $H^s$ functions do not in general glue to $H^s$ functions. Every trace-matching condition, including derivatives required at the chosen regularity, must be included. Moreover both the Poisson contribution and the Green contribution must separately satisfy the conditions needed for the next composition. Cancellation of incompatible interface terms only in their sum does not justify composing the separate summands.

\begin{theorem}[Recursive reconstruction with source terms]\label{recursion}
For an admissible realized chain and compatible tuple,
\begin{equation}\label{recursive}
 u_0=E_0\cdots E_{r-1}u_r+
 \sum_{j=0}^{r-1}E_0\cdots E_{j-1}\mathcal G_jh_j.
\end{equation}
The empty product is the identity. Every term belongs to $\mathscr X_0$. In the specified norms,
\begin{align*}
 \|u_0\|_{\mathscr X_0}\le{}&
 \left(\prod_{i=0}^{r-1}\|E_i\|\right)\|u_r\|_{\mathscr X_r}\\
 &+\sum_{j=0}^{r-1}
 \left(\prod_{i=0}^{j-1}\|E_i\|\right)\|\mathcal G_j\|
 \|h_j\|_{\mathscr Y_j}.
\end{align*}
Grouping two successive steps gives
\begin{equation}\label{twostep}
 u_j=E_jE_{j+1}u_{j+2}+\mathcal G_jh_j+
                              E_j\mathcal G_{j+1}h_{j+1}.
\end{equation}
If every $h_j=0$, only the terminal term in \eqref{recursive} remains.
\end{theorem}
\begin{proof}
The source-corrected identity gives $u_j=E_ju_{j+1}+\mathcal G_jh_j$. Successive substitution proves \eqref{recursive} and \eqref{twostep}; every intermediate summand belongs to the required domain by Definition \ref{chain}. The norm bound follows from boundedness and the triangle inequality.
\end{proof}

The corresponding kernels may be understood as distribution kernels of the bounded composed operators. Writing them as pointwise iterated integrals requires an additional integrability or regularization argument. Fubini is not justified by notation alone. At level $j$ the measure is $d\mu_j=d\vol_{g_j}$ for the specified induced metric.

\begin{proposition}[A sufficient Fubini criterion]\label{fubini}
Let $S_0,\ldots,S_r$ be compact manifolds with finite measures and finite-rank Hermitian bundles. Suppose $E_j$ acts by a measurable kernel $K_j(x_j,x_{j+1})$ and $f$ is terminal data. If, for almost every $x_0$,
\[
 \int_{S_1\times\cdots\times S_r}
 \prod_{j=0}^{r-1}\|K_j(x_j,x_{j+1})\|\,\|f(x_r)\|
 \,d\mu_1\cdots d\mu_r<\infty,
\]
then the iterated kernel formula for $E_0\cdots E_{r-1}f$ is absolutely convergent and independent of the order of integration, with the order of the fibre maps kept fixed, whenever the successive operators are represented by these integrals. In particular this holds for bounded kernels and integrable $f$.
\end{proposition}
\begin{proof}
The norm of the composed fibre map applied to $f$ is bounded by the displayed scalar integrand. Tonelli applied to this bound and Fubini applied in finite bundle trivializations justify the successive integrations. A finite partition of unity makes the conclusion independent of trivialization. If all kernels are bounded, the integral is at most the product of their bounds, the intermediate volumes, and $\|f\|_{L^1}$.
\end{proof}
\begin{remark}
Interior Poisson kernels are smooth when the evaluation point stays away from its own boundary. This does not make every iterated boundary restriction bounded. At singular interfaces one must prove the displayed integrability or use bounded Sobolev operator composition, without identifying it with an unjustified pointwise integral.
\end{remark}

\subsection{One-step and paired-step bookkeeping}
If $\dim_{\R}M_0=m$, a realized real hypersurface chain has
$\dim_{\R}M_j=m-j$. Pairing two steps lowers real dimension by two.
If $m=2n$, an even level has the dimension of a potential complex
$(n-j/2)$-manifold, but complex structure requires a separate theorem.
Odd levels are real intermediates. Intrinsic form degree, cycle codimension
and recursion depth must not be denoted by the same index.

\begin{figure}[H]
\centering
\begin{tikzpicture}[x=1cm,y=1cm,>=Latex,
 lab/.style={font=\small,align=center},
 dim/.style={font=\footnotesize,align=center}]
 \begin{scope}[shift={(0,0)}]
  \fill[blue!7] (0,0) circle (1.22);
  \draw[blue!70!black,thick] (0,0) circle (1.22);
  \draw[orange!85!black,very thick] (-1.22,0)--(1.22,0);
  \fill (0,0) circle (1.8pt);
  \node[lab,above] at (0,1.47) {$M_j=Y\times D_a$};
  \node[dim] at (0,-1.65) {real dimension $d+2$\\$\partial M_j=Y\times S^1_a$};
  \draw[thin] (.8,.9)--(1.35,1.22);
  \node[dim,anchor=west] at (1.35,1.22) {$\partial D_a$};
  \node[dim] at (0,-.67) {normal disk};
 \end{scope}
 \begin{scope}[shift={(4.75,0)}]
  \draw[orange!85!black,very thick] (-1.15,0)--(1.15,0);
  \fill[orange!85!black] (-1.15,0) circle (2.8pt);
  \fill[orange!85!black] (1.15,0) circle (2.8pt);
  \fill (0,0) circle (1.8pt);
  \node[lab,above] at (0,1.47) {$M_{j+1}=Y\times[-a,a]$};
  \node[dim] at (0,-1.65) {real dimension $d+1$\\$\partial M_{j+1}=Y\times\{-a,a\}$};
  \node[dim] at (-1.15,-.34) {$-a$};
  \node[dim] at (1.15,-.34) {$a$};
  \node[dim] at (0,-.83) {selected diameter};
 \end{scope}
 \begin{scope}[shift={(9.65,0)}]
  \draw[blue!35,dashed] (0,0) circle (.7);
  \fill[blue!70!black] (0,0) circle (4pt);
  \node[lab,above] at (0,1.47) {$M_{j+2}=Y\times\{0\}$};
  \node[dim] at (0,-1.65) {real dimension $d$\\terminal zero section};
  \node[dim] at (0,-.95) {point in the normal plane};
 \end{scope}
 \draw[->,thick] (1.6,.25)--(3.2,.25)
    node[midway,above,dim] {one real cut};
 \draw[->,thick] (6.3,.25)--(7.95,.25)
    node[midway,above,dim] {one real cut};
 \draw[<-,blue!70!black,thick] (1.6,-.25)--(3.2,-.25)
    node[midway,below,dim] {$E_j$};
 \draw[<-,blue!70!black,thick] (6.3,-.25)--(7.95,-.25)
    node[midway,below,dim] {$E_{j+1}$};
\end{tikzpicture}
\caption{A paired real step, drawn in the normal plane of the product
model. The common $Y$ factor is suppressed: a point in the right panel
represents the entire terminal manifold. Geometric cuts run to the
right, whereas reconstruction runs to the left. At each arrow the
source-corrected identity is $u_j=E_j u_{j+1}+\mathcal G_jh_j$.
The selected diameter is an interior cut, not the outer circle boundary.
Its assembly into outer boundary data must be specified, as it is in
Proposition~\ref{productchain}. Two real steps alone do not supply a
complex structure.}
\label{fig:chain}
\end{figure}
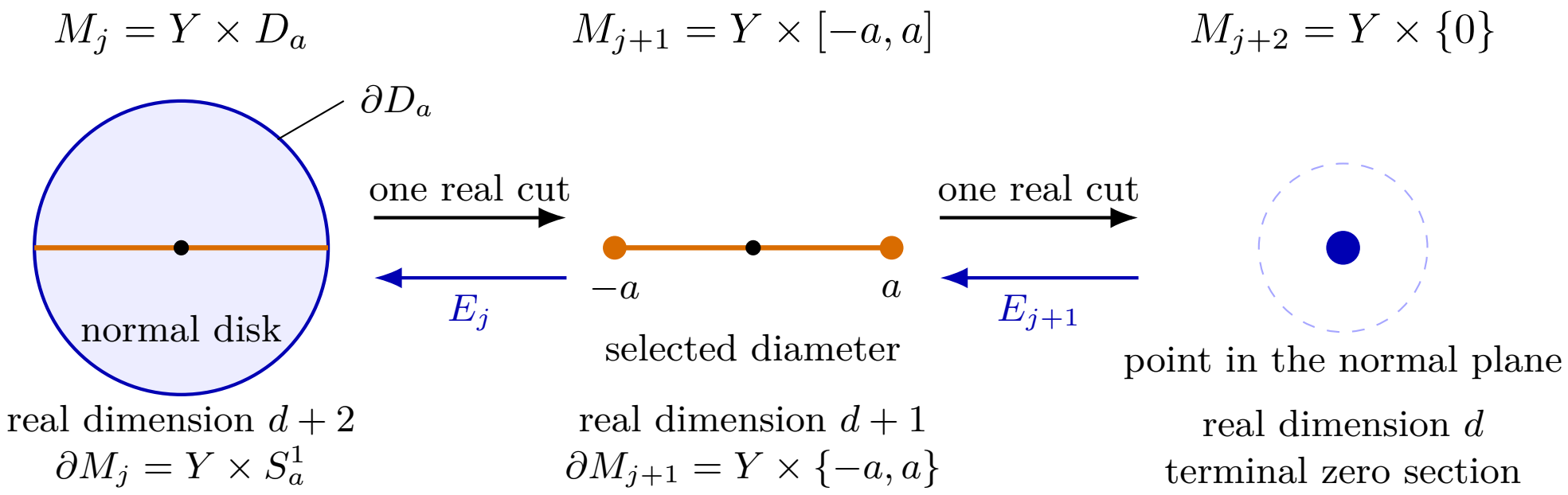

\begin{proposition}[Compatible refinement and propagated defects]\label{refinement}
Let $E_i,\widetilde E_i:\mathscr X_{i+1}\to\mathscr X_i$ be bounded
operators, $0\leq i<r$. Then
\[
 E_0\cdots E_{r-1}-\widetilde E_0\cdots\widetilde E_{r-1}
 =\sum_{j=0}^{r-1}E_0\cdots E_{j-1}(E_j-\widetilde E_j)
 \widetilde E_{j+1}\cdots\widetilde E_{r-1}.
\]
The norm of the difference is bounded by the sum of the products of the
norms of these factors. In particular, if $\mathscr Z_j$ is a Banach space,
$S_j:\mathscr X_{j+1}\to\mathscr Z_j$ and
$R_j:\mathscr Z_j\to\mathscr X_j$ are bounded, and $R_jS_j=E_j$ on the
admissible domain, replacing $E_j$ by these two successive arrows preserves
the operator product. In a source-corrected chain, the source terms and
their transfers must also remain compatible.
\end{proposition}
\begin{proof}
Insert the mixed products in which the factors are changed one at a time
and telescope. Submultiplicativity gives the estimate. Exact factorization
makes every defect zero. For the source-corrected formula the same reasoning
applies to each term, provided the source data and their maps are preserved.
\end{proof}
This is the precise conditional operator meaning of refinement invariance.
Equality of pairings follows after applying any common continuous linear
functional. It does not imply that independently cut Dirichlet Green
operators agree: that requires the transmission data in
Theorem \ref{transmission}. The half-derivative boundary-to-interior gain
cannot be iterated as a global Sobolev gain without the assembly maps and
matching traces of Definition \ref{chain}; this is a requirement of the realized-chain hypotheses.

\section{Examples and compatibility tests}\label{sec:examples}
\begin{example}[Restriction need not preserve harmonicity]\label{restrict}
For the scalar Laplacian in the plane, $u(x,y)=x^2-y^2$ is harmonic. On the line $y=0$ its restriction is $x^2$, whose one-dimensional Laplacian is nonzero. Thus ambient harmonicity does not supply $h_1=0$ in Theorem \ref{recursion}. This scalar example already rules out an unrestricted inference for all Dirac-bundle components.
\end{example}

\begin{example}[One-step normalization]
On $[0,L]$ with $Q=i\,d/dx$, $P=-d^2/dx^2$, the Dirichlet kernel is
\[
G(x,y)=\frac{\min(x,y)(L-\max(x,y))}{L}.
\]
Its inward derivatives at $y=0,L$ are $1-x/L$ and $x/L$. The Poisson formula therefore gives $u(x)=(1-x/L)f(0)+(x/L)f(L)$, fixing the normal sign.
\end{example}

\begin{example}[A nonconstant realized two-step chain]\label{cylinder}
Let $M_0=[0,L]\times S^1$ with the flat metric, $V_0=\Lambda^*T^*M_0\otimes\C$ and $Q_0=d+d^*$. Its scalar sector has $P_0=-\partial_t^2-\partial_\theta^2$. Both boundary circles are totally geodesic. Their induced restricted Dirac bundles have the same fibre rank, and their squares act componentwise as $-\partial_\theta^2$ in the parallel trivialization. Cut each circle at $0,\pi$, obtaining four intervals $M_1$, and let $M_2$ consist of their endpoints with the shared values specified below.

Use admissible scalar traces which extend to smooth, even, $\pi$-periodic functions on each circle. At finite Sobolev regularity use these symmetry subspaces of the global periodic Sobolev spaces, with their periodic Sobolev norms, and restrict them to the intervals. This definition includes all interface compatibility, including at critical trace exponents. The terminal values are constant on the endpoints belonging to each original circle; $E_1$ reconstructs these constants on the intervals. For sources use the even, $\pi$-periodic zero-mean subspace, with the same copies on the intervals. Its Dirichlet Green image glues: on the Fourier generators
\[
 \mathcal G_1(\cos(q\theta))=
       \frac{\cos(q\theta)-1}{q^2},\qquad q=2m,\ m\ge1.
\]
Fourier expansion and the Dirichlet estimates extend this boundedly to the stated source spaces. Thus both summands satisfy the interface requirements, and $I_0$ is the bounded assembly map to the two boundary circles. More precisely, let
$\mathscr X_1$ be the paired global even, $\pi$-periodic $H^{5/2}$
spaces restricted to the four intervals, with the transported global norms.
Let $\mathscr X_0$ be their $P_0$-harmonic Poisson extensions in
$H^3(M_0,V_0)$ and give it the $H^3$ norm. Take $\mathscr Y_0=0$,
and for $\mathscr Y_1$ use the paired even, $\pi$-periodic,
zero-mean $H^{1/2}$ source spaces restricted to those intervals.
Together with the two-dimensional terminal space, these choices give
$s_0=3$ and $s_1=5/2$. Proposition~\ref{elliptic} and the displayed
Fourier formula verify every boundedness condition in
Definition~\ref{chain}.

For $q=2m$, set $u_0(t,\theta)=e^{qt}\cos(q\theta)$. It is $P_0$-harmonic. On the intervals the restricted data have $h_1=q^2u_1$, while $h_0=0$. The endpoint values are $1$ on the lower circle and $e^{qL}$ on the upper circle. Consequently
\[
 E_0E_1u_2=b(t),\qquad
 E_0\mathcal G_1h_1=e^{qt}\cos(q\theta)-b(t),\quad
 b(t)=1+\frac{e^{qL}-1}{L}t.
\]
Equation \eqref{twostep} reconstructs $u_0$ exactly. Any finite linear combination of these modes gives another example, so this is not confined to constant sections. It demonstrates two real dimension drops and the necessity of source terms. It does not construct a complex hypersurface or prove the Hodge-specific geometric recursion.
\end{example}

\subsection{A projective product-neighborhood test}\label{producttest}
The next construction puts the second cut on a genuine complex hypersurface.
It is a deliberately narrow geometric model, with all transfers specified;
it does not identify the first-order restricted module with an intrinsic
Dolbeault module.

\begin{proposition}[Two real cuts ending on a complex hypersurface]
\label{productchain}
Let $Y$ be a smooth connected projective K\"ahler manifold and
$X=Y\times\mathbf P^1$. Fix an affine coordinate $z=x+iy$ near $0$, a
closed coordinate disk $D_a=\{|z|\leq a\}$, and the product metric
$g_Y+dx^2+dy^2$ on $M_0=Y\times D_a$. Put
\[
 M_1=Y\times[-a,a]\quad(y=0),\qquad M_2=Y\times\{0\}=H.
\]
On the full ambient Dolbeault--Dirac module
$V_0=\Lambda^{0,*}T^*X|_{M_0}$ take
$Q_0=\sqrt2(\bar\partial+\bar\partial^*)$ and $P_0=Q_0^2$.
At each cut use the \emph{restricted ambient bundle} with the corrected
induced Clifford action and connection of Theorem~\ref{induced}; denote
the successive squares by $P_1,P_2$. In the parallel product
trivialization their differential expressions are
\[
 P_0=P_Y-\partial_x^2-\partial_y^2,\qquad
 P_1=P_Y-\partial_x^2,\qquad P_2=P_Y,
 \quad P_Y=2\Box_{\bar\partial,Y}.
\]
All components of the full Dirichlet realizations of $P_0$ and $P_1$
have zero kernel. For $q\geq0$, let
$\mathcal K_q=\ker(P_Y|_{\Omega^{0,q}(Y)})$, with the normal exterior factor
of degree zero, and put
\[
 b(x)=\cosh a+\frac{\sinh a}{a}x,\qquad c(x)=e^x-b(x).
\]
On $\mathscr X_2=\mathcal K_q$ and
$\mathscr X_1=\mathcal K_q\otimes\operatorname{span}\{b,c\}$ define the
bounded finite-dimensional boundary map
$I_1(s)=(e^{-a}s,e^as)$, so that $E_1s=b(x)s$.
Define the even harmonic extension on $\mathscr X_1$ by
\[
 \mathscr H(bs)=b(x)s,\qquad
 \mathscr H(cs)=(e^x\cos y-b(x))s.
\]
With $\mathscr X_0=\mathscr H\mathscr X_1$, source spaces
$\mathscr Y_0=\{0\}$ and
$\mathscr Y_1=\{-e^xs:s\in\mathcal K_q\}$, set
$I_0(v)=\operatorname{Tr}_{\partial M_0}\mathscr H(v)$, and let $E_0$
be the full Dirichlet Poisson extension of this trace. Then
$E_0v=\mathscr H(v)$ and, for $s\in\mathcal K_q$,
\[
 u_0=e^x\cos y\,s,\quad u_1=e^xs,\quad u_2=s,
 \qquad h_0=P_0u_0=0,\quad h_1=P_1u_1=-e^xs,
\]
\begin{equation}\label{productidentity}
 u_0=E_0E_1u_2+E_0\mathcal G_1h_1,
 \qquad \mathcal G_1h_1=c(x)s\ne0\quad(s\ne0).
\end{equation}
The maps and identity are bounded for the indicated finite-dimensional
spaces with any fixed Sobolev norms, including $H^s$ for $s\geq2$.
\end{proposition}
\begin{proof}
The two cuts are totally geodesic and their normal fields are parallel, so
the induced connection has no correction term in these coordinates.
The Clifford anticommutation relations give the displayed squares; the
product splitting of the Dolbeault Laplacian gives $P_Y$ on the tangential
factor. Integration by parts shows the Dirichlet energy on $M_i$ equals
$\|Q_i v\|^2$. Alternatively, separation into the nonnegative spectrum
of $P_Y$ and the strictly positive Dirichlet spectrum of the disk or
interval proves that both second-order Dirichlet kernels vanish.

The function $b$ is affine, with $b(\pm a)=e^{\pm a}$, and $c$ vanishes
at both endpoints. Since $P_Ys=0$, one has
$P_1(cs)=-e^xs$. Thus the Dirichlet Green inverse sends $-e^xs$ to
$cs$, while the Poisson extension of $I_1s$ is $bs$. The two displayed
extensions by $\mathscr H$ are $P_0$-harmonic and restrict at $y=0$ to
$bs$ and $cs$; uniqueness of the disk Dirichlet problem proves
$E_0=\mathscr H$ on this space. Adding them yields
$e^x\cos y\,s$. Finite dimensionality gives all asserted fixed-norm
bounds. The end hypersurface $H$ is complex because $z=0$.
\end{proof}
\begin{remark}[Normal multiplicity and the precise limit]
At $H$, the full restricted ambient exterior module is
$\Lambda^{0,*}T^*Y\otimes\Lambda^{0,*}\C$, which has two normal exterior
degrees. Projection to normal degree zero commutes with $P_2$ in this
product, and its square-level action is $P_Y$. This does not identify
the induced \emph{first-order} Dirac operator with the intrinsic
Dolbeault operator, nor establish a general Hodge-cohomology descent.
The flat product metric is used only on the displayed coordinate
neighborhood; no globally flat metric on $\mathbf P^1$ is asserted.

The finite-dimensional map $\mathscr H$ is not a bounded even harmonic
continuation on the full interval Sobolev scale. For high-frequency
$\sin(kx)$, the even continuation $\sin(kx)\cosh(ky)$ grows
exponentially at fixed $y\ne0$, while its interval Sobolev norms grow
polynomially. Such a map cannot be substituted without qualification
for a uniform moving-domain transfer. For nontrivial normal bundles a
single global product coordinate is also absent.
\end{remark}
\begin{remark}[The role of the product hypothesis]
The selected diameter in Proposition~\ref{productchain} uses a trivial
normal bundle. Proposition~\ref{normalobstruction} gives a concrete
obstruction to making that selection globally. The invariant disk
lift in Proposition~\ref{disklift} avoids a selected diameter but
provides only one source-corrected stage.
\end{remark}

\section{Artificial interfaces and decomposition independence}\label{interfaces}
The differential expression on each piece does not determine the global
inverse. Both value and conormal matching enter the realization;
see~\cite[Sections 1.3--1.6]{Grubb1996} and~\cite[Chapters 10--11]{Grubb2009}.
The following elementary example isolates the interface contribution.
\begin{example}[Independent Dirichlet inverses]\label{splitexample} Let $P=-d^2/dx^2$ on $[-1,1]$ with zero data at $\pm1$. For source $1$, the global solution is
\[
 u_{\rm global}(x)=\frac{1-x^2}{2}.
\]
Solve separately on $[-1,0]$ and $[0,1]$, also imposing zero data at the artificial interface. The assembled solution is
\[
 u_{\rm split}(x)=\frac{|x|-x^2}{2}.
\]
It has derivative jump $1$ at $0$, so distributionally
\[
 P u_{\rm split}=1-\delta_0\ne1.
\]
Thus the sum of the two Dirichlet Green solutions does not equal the global Green solution; their values at $0$ already differ. The operator is the square of $Q=i\,d/dx$, so the example lies within the Dirac-bundle setting. It shows why an interface correction is necessary.
\end{example}

For a general second-order problem, a piecewise solution with matching values also needs matching conormal flux to avoid interface sources. For a homogeneous global problem, uniqueness proves equality only after the global PDE, all transmission conditions and the same external boundary data have been established. A piecewise corrector cannot be declared globally harmonic solely because the cut has measure zero.

\begin{definition}[Transmission-compatible piecewise section]\label{transmissiondef}
Let a smooth interior hypersurface $\Sigma$ split $M$ into two smooth pieces $M_+$ and $M_-$, with no corners at the external boundary. For $P=\nabla^*\nabla+\mathcal R$ with smooth Hermitian coefficients, a pair $u_\pm\in H^2(M_\pm,V)$ is transmission-compatible if its value traces agree in $H^{3/2}(\Sigma,V|_\Sigma)$ and
\[
 \nabla_{n_+}u_++\nabla_{n_-}u_-=0
 \quad\hbox{on }\Sigma,
\]
where $n_\pm$ are the outward normals of the pieces. The flux equality is in $H^{1/2}(\Sigma,V|_\Sigma)$.
\end{definition}
\begin{figure}[tbp]
\centering
\begin{tikzpicture}[x=1cm,y=1cm,>=Latex,
 lab/.style={font=\small,align=center}]
 \filldraw[fill=blue!9,very thick,draw=blue!65!black]
    (-3.65,0) ellipse (3.1 and 1.6);
 \filldraw[fill=orange!11,thick,dashed,draw=black]
    (-2.85,0) ellipse (1.05 and .85);
 \node[lab] at (-5.1,.8) {$M_-$};
 \node[lab] at (-2.65,.33) {$M_+$};
 \node[lab,above] at (-3.65,1.72) {closed artificial interface $\Sigma$};
 \draw[thin] (-2.85,.85)--(-2.85,1.14)--(-3.3,1.64);
 \node[lab] at (-3.65,-2.03) {outer boundary $\partial M$: prescribed Dirichlet data};
 \fill[blue!75!black] (-5.25,-.38) circle (2.5pt);
 \node[lab,below] at (-5.25,-.48) {source $x$};
 \draw[->,thick,blue!70!black] (-3.9,.08)--(-3.25,.08);
 \node[lab,blue!70!black] at (-3.52,.35) {$n_-$};
 \draw[->,thick,orange!85!black] (-3.9,-.08)--(-4.55,-.08);
 \node[lab,orange!85!black] at (-4.48,-.34) {$n_+$};
 \node[lab,anchor=west,text width=5.3cm] at (0,.65)
   {$u_-|_\Sigma=u_+|_\Sigma=t$};
 \node[lab,anchor=west,text width=5.3cm] at (0,-.02)
   {$\nabla_{n_-}u_-+\nabla_{n_+}u_+=0$};
 \node[lab,anchor=west,text width=5.3cm] at (0,-.94)
   {same global Green kernel\\on both sides of $\Sigma$};
\end{tikzpicture}
\caption{Transmission across a closed artificial cut disjoint from
the external boundary, drawn schematically in two dimensions.
The outward normals of the two pieces are
opposite. The interface carries a common value and matching flux,
rather than an extra homogeneous Dirichlet condition. For independently
inverted piecewise Dirichlet problems, the missing trace $t$ is restored
by the two Poisson corrections in~\eqref{piecewiseinterface}.}
\label{fig:transmission}
\end{figure}
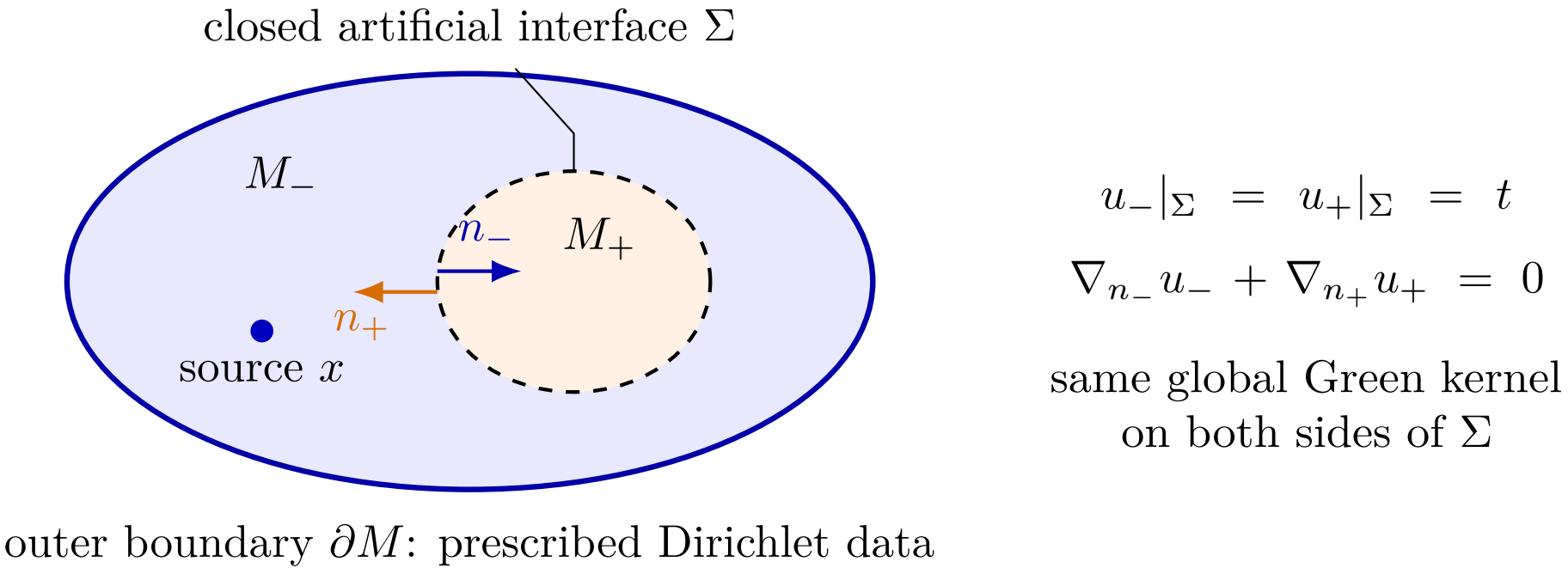

\begin{theorem}[Transmission reconstruction]\label{transmission}
Assume $0\notin\sigma(P_D)$. If a transmission-compatible pair satisfies $Pu_\pm=f|_{M_\pm}$ for $f\in L^2(M,V)$ and has external trace $g\in H^{3/2}(\partial M,V)$, then its assembled section is the unique global $H^2$ solution and equals
\[
 u=\mathcal P g+\mathcal G f.
\]
Consequently any two such decompositions reconstruct the same section when $f$ and $g$ agree.
\end{theorem}
\begin{proof}
Equality of the value traces assembles the pair into an $H^1$ section. Integrating by parts on both pieces against a smooth global test section leaves an interface term given by the sum of the two outward normal derivatives. It vanishes by the flux condition. Thus $Pu=f$ distributionally on $M$, with the stated external trace. Elliptic interior and Dirichlet boundary regularity give $u\in H^2$ \cite{Grubb2009,Taylor1996}. Subtract $\mathcal P g+\mathcal G f$ and use the zero-trace kernel assumption. The same uniqueness proves the last assertion.
\end{proof}
\begin{theorem}[Cut invariance of the global Green integral]\label{globalcut}
Suppose $\partial M\ne\varnothing$ and $0\notin\sigma(P_D)$, with $P$ and
$\mathcal G=P_D^{-1}$ as in Definition~\ref{diracdata}. Let a smooth closed
interior hypersurface $\Sigma$ separate $M$ into smooth pieces $M_1,M_2$;
assume it does not meet $\partial M$. For $f\in L^2(M,V)$ put $u=\mathcal Gf$.
Then, as an identity of $H^2(M,V)$ sections,
\begin{equation}\label{globalcutintegral}
 u(y)=\int_{M_1}G_x(y)f(x)\,d\vol_g(x)
     +\int_{M_2}G_x(y)f(x)\,d\vol_g(x).
\end{equation}
The integrals denote the global Green operator applied to the two
zero-extended source restrictions. Their sum is independent of $\Sigma$.
For every source point $x\notin\Sigma$, the restrictions in the evaluation
variable $y$ of the \emph{same} global kernel $G_x$ have equal value traces
across $\Sigma$ and opposite outward conormal traces there (away from $x$).
No homogeneous boundary condition is imposed on $\Sigma$.
\end{theorem}
\begin{proof}
The disjoint source decomposition $f=\mathbf1_{M_1}f+\mathbf1_{M_2}f$
holds almost everywhere; applying the fixed linear operator $\mathcal G$
proves \eqref{globalcutintegral}. The integral notation is interpreted
distributionally where the kernel is singular and almost everywhere where
pointwise integration is available. Off its source, $G_x(\cdot)$ solves the
same elliptic equation across the artificial surface and is smooth there.
Its two restrictions therefore have the same trace and covariant normal
derivative. Since $n_2=-n_1$ on $\Sigma$, their outward conormal terms cancel
in the two Green identities. The same cancellation holds for $u\in H^2$ in
the Sobolev trace sense. The outer Dirichlet condition is that of $P_D$;
there is no new condition at the cut.
\end{proof}
\begin{proposition}[The interface correction for piecewise Dirichlet kernels]\label{interfacecorrection}
Under the assumptions of Theorem~\ref{globalcut}, assume in addition that
the full Dirichlet realizations $P_{i,D}$ on $M_i$ are invertible. Let
$\mathcal G_i=P_{i,D}^{-1}$ and let $\mathcal P_i t$ solve $Pv=0$ on $M_i$
with trace $t$ on $\Sigma$ and zero trace on the outer boundary of $M_i$.
For $f\in L^2(M,V)$ define $v_i=\mathcal G_i(f|_{M_i})$ and
$t=\operatorname{Tr}_{\Sigma}(\mathcal Gf)$. Then
\begin{equation}\label{piecewiseinterface}
 (\mathcal Gf)|_{M_i}=v_i+\mathcal P_i t,\qquad i=1,2,
\end{equation}
and $t$ satisfies the interface equation in $H^{1/2}(\Sigma,V|_\Sigma)$
\begin{equation}\label{dtninterface}
 (\Lambda_1+\Lambda_2)t
 =-\bigl(\nabla_{n_1}v_1+\nabla_{n_2}v_2\bigr)|_\Sigma,
 \qquad \Lambda_i t:=\nabla_{n_i}(\mathcal P_i t)|_\Sigma.
\end{equation}
Conversely, a trace $t\in H^{3/2}(\Sigma,V|_\Sigma)$ solving
\eqref{dtninterface} and defining $H^2$ solutions $v_i+\mathcal P_i t$
assembles these solutions into $\mathcal Gf$. The assumption on $t$ can be
weakened using the corresponding weak conormal trace spaces.
\end{proposition}
\begin{proof}
The restriction of $u=\mathcal Gf$ and $v_i$ solve the same inhomogeneous
equation on $M_i$. Their difference is $P$-harmonic, vanishes at the outer
boundary, and has trace $t$ on $\Sigma$, giving \eqref{piecewiseinterface}
by uniqueness of the local Dirichlet problem. The global $H^2$ section $u$
has matching values and conormal derivatives; inserting
\eqref{piecewiseinterface} yields \eqref{dtninterface}. Conversely the
common trace $t$ gives matching values, and \eqref{dtninterface} gives
matching flux. Theorem~\ref{transmission} then identifies the assembly
with $\mathcal Gf$. Thus independent Dirichlet convolutions alone generally
omit the two Poisson corrections $\mathcal P_i t$.
\end{proof}
\begin{remark}[Fundamental sections and artificial cuts]\label{historicalcut}
A global fundamental section which solves the exact delta equation
and has the prescribed outer Dirichlet trace is, by invertibility,
the unique global Dirichlet Green section. Its restrictions have
transmission traces at an artificial cut, rather than additional
zero Dirichlet traces. If a local parametrix is used, its residual
source must be retained as in Proposition~\ref{corrector}. If an exact
fundamental section lacks the outer boundary condition, its harmonic
boundary correction must be added. Agreement of values at the cut
without agreement of conormal derivatives does not yield a global
solution. The measure-zero property of the cut justifies partitioning
a fixed global integral; it does not identify inverses defined using
different boundary conditions.
\end{remark}

\begin{remark}
This is a theorem about a fixed global operator and fixed complete data. It is not invariance of arbitrary dimension-changing constructions. Corners, changing operators and singular strata require separate results. The preceding split-interval counterexample violates precisely the flux condition.
\end{remark}

\section{Fixed-domain parameter differentiation}\label{families}
The following elementary identities prepare the moving-geometry analysis but do not establish a Nash--Moser theorem.
\begin{proposition}[Variation of the inverse and Poisson operator]\label{variation}
Pull a differentiable family of Dirichlet problems to fixed bundle and Sobolev spaces, with the trace operator fixed. Suppose $P_a:H^s\cap H^1_0\to H^{s-2}$ is invertible near the parameter in question, and write $\mathcal G_a=P_{a,D}^{-1}$. If the coefficients vary differentiably in the operator norms used, then
\begin{align}
 D\mathcal G_a[v]&=-\mathcal G_a(DP_a[v])\mathcal G_a,\label{greenvar}\\
 D\mathcal P_a[v]f&=-\mathcal G_a(DP_a[v])\mathcal P_af.\label{poissonvar}
\end{align}
For a differentiable family $I_{j,a}$ and $E_{j,a}=\mathcal P_{j,a}I_{j,a}$,
\[
DE_{j,a}[v]=-\mathcal G_{j,a}(DP_{j,a}[v])\mathcal P_{j,a}I_{j,a}
                 +\mathcal P_{j,a}(DI_{j,a}[v]).
\]
\end{proposition}
\begin{proof}
On fixed Sobolev spaces the inverse map is differentiable, as follows
from the resolvent identity. A common bounded trace extension $E$
gives $\mathcal P_a=E-\mathcal G_aP_aE$, so its differentiability
is justified as well. Differentiate $P_a\mathcal G_a=I$ on the
fixed Dirichlet domain to obtain \eqref{greenvar}. Differentiate $P_a\mathcal P_af=0$ and $\Tr\mathcal P_af=f$. The derivative has zero trace and source $-(DP_a[v])\mathcal P_af$, giving \eqref{poissonvar}. The last assertion is the product rule.
\end{proof}
\begin{proposition}[Compact parameter families]\label{uniformfamily}
Let $K$ be a compact parameter set. Suppose, after fixed-domain
identifications, $a\mapsto P_{a,D}$ is continuous as a family of
invertible operators from $H^s\cap H^1_0$ to $H^{s-2}$ for a
fixed $s\ge2$, and $a\mapsto P_a$ is continuous from $H^s$ to
$H^{s-2}$. Then $\mathcal G_a$ and $\mathcal P_a$ have uniformly
bounded norms on the indicated Sobolev scales for $a\in K$.
\end{proposition}
\begin{proof}
Inversion is continuous on the invertible bounded operators between
two fixed Banach spaces: for $P_b$ close to $P_a$, invert
$I+\mathcal G_a(P_b-P_a)$ by a Neumann series. Thus
$a\mapsto\mathcal G_a$ is norm-continuous. Compactness bounds
its norm, and the formula
$\mathcal P_a=E-\mathcal G_aP_aE$ with a common trace extension
bounds the Poisson norm. For a geometric family one verifies the
stated continuity and elliptic regularity from uniform coefficient
and ellipticity bounds; see~\cite{Grubb1996,Grubb2009}.
\end{proof}
\begin{remark}
An open neighborhood in an infinite-dimensional parameter space
need not be compact. Uniform bounds there, control of derivative
loss, and smooth tame dependence require separate estimates.
Propositions~\ref{variation} and~\ref{uniformfamily} do not
supply those estimates.
\end{remark}

\section{Normal disk bundles and global realizations}\label{sec:normal}
The product model separates two real directions in a trivial complex
normal line. This separation need not exist globally.

\begin{proposition}[Obstruction to a selected normal diameter]\label{normalobstruction}
Let $Y$ be a compact complex hypersurface of a complex manifold $X$,
and let $N=N_{Y/X}$ be its complex normal line bundle. A cooriented
real hypersurface $S\subset X$ containing $Y$ determines a nowhere-zero
real section of the underlying oriented rank-two bundle $N_{\R}$.
Consequently $c_1(N)=0$. If $Y=\mathbf P^{n-1}\subset\mathbf P^n$
is a hyperplane and $n\ge2$, there is no such cooriented $S$.
In this hyperplane case there is also no real line subbundle of
$N_{\R}$, so an unoriented family of normal diameters is impossible.
\end{proposition}
\begin{proof}
Choose a Hermitian metric on $X$. A global unit normal to the
cooriented $S$, restricted to $Y$, is orthogonal to $TY$ and is
nonzero in $N_{\R}$. A nonzero real section $v$ and its rotation
$Jv$ form an oriented frame; equivalently, $v$ is a nonzero section
of the complex line $N$. Thus $N$ is trivial and $c_1(N)=0$.

For a hyperplane the transverse affine coordinate changes by the
transition functions of $\mathcal O(1)$, so
$N\simeq\mathcal O(1)|_{\mathbf P^{n-1}}$. Its first Chern class
restricts to the generator on any projective line and is nonzero;
see~\cite{Huybrechts2005,BoTu82} for these standard normal-bundle and
Chern-class descriptions. This excludes cooriented $S$. Finally,
every real line bundle over $\mathbf P^{n-1}$ is orientable, since
$H^1(\mathbf P^{n-1};\Z/2)=0$, and an oriented real line bundle is
trivial. A real line subbundle of $N_{\R}$ would therefore have a
nonzero section, giving the same contradiction.
\end{proof}

\begin{remark}
The general implication above concerns a \emph{cooriented}
hypersurface. Without coorientation a real line bundle need not
have a global nonzero section. The stronger unoriented conclusion
for a hyperplane uses the vanishing of its first cohomology group;
it is not asserted for every base. This obstruction concerns the
selected-diameter construction, not every possible invariant
dimension-changing procedure.
\end{remark}

The following one-stage construction needs no chosen normal diameter.
\begin{proposition}[One-stage source-corrected disk lift]\label{disklift}
Let $L\to Y$ be a smooth Hermitian complex line bundle over compact
$Y$, $M=D_a(L)$, and $V=\pi^*V_0$. Let a smooth Laplace-type $P$
on $V$ have an invertible full Dirichlet realization. For a smooth
radial profile $\chi(r^2)$ equal to one near the zero section and
nonzero at the outer boundary, set $Js=\chi(r^2)\pi^*s$,
$b_s=\Tr Js$, $h_s=PJs$. For each integer $m\ge2$, the trace lies in $H^{m-1/2}(\partial M,V|_{\partial M})$ when $s\in H^m(Y,V_0)$, and $h_s\in H^{m-2}(M,V)$. Then
\[
Js=\mathcal P b_s+\mathcal G h_s.
\]
For every integer $m\ge2$, $J:H^m(Y,V_0)\to H^m(M,V)$ and
$s\mapsto h_s:H^m(Y,V_0)\to H^{m-2}(M,V)$ are bounded at fixed
geometry. This is a global nonproduct \emph{one-stage} lift, not a
reverse restriction or a second real stage.
\end{proposition}
\begin{proof}
The squared fibre radius is smooth at the zero section. In finite
bundle charts derivatives of $Js$ through order $m$ are bounded
smooth coefficients times base derivatives of $s$ through order $m$.
Integration over compact fibres gives the first bound; applying $P$
gives the second. The trace theorem supplies $b_s\in H^{m-1/2}(\partial M)$; the Poisson solution with this trace lies in $H^m(M)$ under the stated elliptic realization. The difference of the two sides has zero trace
and zero $P$-image, hence vanishes by Dirichlet uniqueness.
\end{proof}
\begin{remark}[Scope of the disk lift]
Proposition~\ref{disklift} is an extension-plus-Green identity at fixed
geometry. Its boundary is the circle bundle $S_a(L)$, not a pair
of globally selected normal directions. It proves neither a reverse
restriction map nor a second ordinary Dirichlet stage at the zero
section. A collapse of the circle fibres requires a separately
specified operator and domain; it is not an ordinary boundary
problem on a smooth manifold of one lower dimension.
\end{remark}

\section{Geometric scope}\label{sec:scope}
The reconstruction theorem has two distinct inputs: a realized family
of geometric levels and the bounded maps of Definition~\ref{chain}.
It proves a formula for data already satisfying these hypotheses.
It does not produce the levels or the assembly maps from arbitrary
terminal data. The cylinder gives a realized infinite-dimensional
symmetry subspace; Proposition~\ref{productchain} gives an explicit
finite-dimensional product example. The high-frequency continuation
test following that proposition prevents identifying its finite-mode
extension with an unrestricted Sobolev operator.

The induced module is a restricted module of unchanged fibre rank.
Any reduction to an intrinsic de Rham or Dolbeault module must
identify the summand or quotient and verify its connection, operator,
and grading. Pairing two real dimension drops supplies the correct
real dimension for a complex hypersurface but does not supply its
complex structure. Nor does a formal iteration eliminate interior
sources: those terms remain in~\eqref{recursive} unless their
vanishing has been proved.

For a moving geometric construction one must pull all bundles and
domains to fixed reference spaces before using
Proposition~\ref{variation}. Uniform bounds on a full parameter
neighborhood, including all assembly and interface operators, are
additional analytic assertions. The fixed-domain identities here do
not imply a smooth tame inverse for a nonlinear problem.

\begin{proposition}[Ambient boundaries and cohomological pairings]\label{boundaryclass}
Let $i:B\to X$ be a smooth compact oriented $(d+1)$-dimensional
chain with boundary, and let $Z=i_*(\partial B)$ with its boundary
orientation. For every smooth closed $d$-form $\alpha$ on $X$,
\[
\int_Z\alpha=0.
\]
In particular, a nonempty compact complex $k$-submanifold of a
K\"ahler manifold cannot be such an ambient boundary.
\end{proposition}
\begin{proof}
Stokes' theorem gives $\int_Z\alpha=\int_Bi^*(d\alpha)=0$.
For a complex $k$-submanifold and K\"ahler form $\kappa$,
the form $\kappa^k/k!$ restricts to its positive volume form,
so its integral is strictly positive. This contradicts the boundary
identity. The current-theoretic version follows from the same
boundary pairing; compare~\cite{BoTu82}.
\end{proof}

Thus analytic reconstruction alone does not provide the cohomology
class of a cycle or preservation of a rational period lattice. Such
claims require additional geometric and cohomological arguments.
They are outside the theorems of this paper.

\section{Conclusions}\label{sec:conclusions}
We have formulated Green--Poisson reconstruction for sections of
Hermitian Dirac bundles using a specified, invertible full Dirichlet
realization of the Dirac Laplacian. The regularized boundary proof
makes the kernel convention and normal sign explicit. The induced
hypersurface connection supplies compatible restricted Clifford
modules, with their multiplicities retained.

For an admissible realized chain, the recursive reconstruction
formula separates the transferred terminal data from the source
contributions generated at each intermediate level. The transmission
results identify the common trace and matching conormal flux needed
to reconstruct a global solution from pieces. They also explain why
partitioning one fixed global Green integral and summing independent
piecewise Dirichlet solutions are different operations. The cylinder
and the complex product-neighborhood example verify these statements
in explicit settings and exhibit nonzero intermediate sources.

The normal disk-bundle construction gives a global one-stage lift
without choosing a normal diameter. The normal-bundle obstruction
shows why the selected-diameter realization in the product example
does not extend automatically to nontrivial normal geometry.
Together, these results specify an analytic framework in which a
proposed dimensional construction can be checked step by step.

For the intended Hodge application, the remaining work is to realize
the required geometric chains and bounded transfers, establish the
necessary uniform estimates for the nonlinear problem, and prove
the claimed identification with prescribed rational Hodge classes.
Those are additional tasks for the companion investigation. The
present paper establishes the stated reconstruction results under
their explicit hypotheses and supplies exact models and compatibility
tests for that further work.

\appendix\section{Regularized proof of the boundary representation}\label{appendix:poisson}
Fix $x\in M^\circ$ and $\xi\in V_x$. Take a small coordinate ball
around $x$ disjoint from $\partial M$, a smooth bundle trivialization
on that ball, and a nonnegative scalar approximate identity with
respect to $d\vol_g$. Transport $\xi$ smoothly in this trivialization
and multiply by that approximate identity to obtain
$\rho_\epsilon\in C_c^\infty(M^\circ,V)$. Then
\[
\int_M\ip{\rho_\epsilon(y)}{u(y)}\,d\vol_g(y)
       \longrightarrow\ip{\xi}{u(x)}
\]
for every smooth $u$. This is independent of the trivialization
because all such smooth extensions have the same value at $x$.

Put $v_\epsilon=\mathcal G\rho_\epsilon$. Elliptic Dirichlet
regularity makes it smooth up to the boundary, with
$Pv_\epsilon=\rho_\epsilon$ and $\Tr v_\epsilon=0$.
For $Pu=0$, Lemma~\ref{greenidentities} gives
\[
\int_M\ip{\rho_\epsilon}{u}
       =-\int_{\partial M}\ip{c(\nu)Qv_\epsilon}{u}.
\]
The term involving $c(\nu)v_\epsilon$ vanishes by the zero trace.
The Schwartz kernel of the inverse is smooth away from its
diagonal, including where one variable lies in the boundary and
the other stays in a compact interior set; its differentiated
boundary kernels have the same property
\cite[Chapters 10--11]{Grubb2009}; see also~\cite{Grubb1996}.
Consequently, on a fixed boundary collar separated from the source,
\[
v_\epsilon(\cdot)\longrightarrow G_x(\cdot)\xi
\]
with every derivative needed in the boundary integral. Passing to
the limit yields
\[
\ip{\xi}{u(x)}
  =-\int_{\partial M}\ip{c(\nu_y)Q_yG_x(y)\xi}{u(y)}
  =\int_{\partial M}\ip{A_x(y)\xi}{u(y)}.
\]
This proves~\eqref{pairing}. The argument uses Green's identity
only for the smooth $v_\epsilon$, not directly for the singular
section $G_x\xi$.

\section{Closed components and harmonic projections}\label{appendix:reduced}
\begin{proposition}[Reduced Green operator on a closed manifold]\label{reducedgreen}
Let $M$ be closed and let $P=Q^2$. Let $\Pi$ be the $L^2$-orthogonal
projection onto the finite-dimensional space $\ker P$. There is a
bounded reduced inverse on each elliptic Sobolev scale,
\[
\mathcal G^{\mathrm{red}}
 =(P|_{(\ker P)^\perp})^{-1}(I-\Pi),
\]
and every smooth section satisfies
\[
u=\Pi u+\mathcal G^{\mathrm{red}}Pu.
\]
For a measurable partition $M=M_1\cup M_2$ up to a null set and
$f\in L^2$, one has
\[
\mathcal G^{\mathrm{red}}f
 =\mathcal G^{\mathrm{red}}(\mathbf1_{M_1}f)
  +\mathcal G^{\mathrm{red}}(\mathbf1_{M_2}f).
\]
The equation of this normalized solution is $Pu=f-\Pi f$.
\end{proposition}
\begin{proof}
The self-adjoint elliptic operator has discrete spectrum, finite
kernel, and a positive spectral gap on $(\ker P)^\perp$. Inverting
the nonzero eigenvalues gives $\mathcal G^{\mathrm{red}}$ on $L^2$;
elliptic regularity gives its Sobolev bounds
\cite{Gilkey1995,Taylor1996}. The spectral decomposition gives
$\mathcal G^{\mathrm{red}}Pu=(I-\Pi)u$. Linearity applied to the
source partition proves the last identity.
\end{proof}

\begin{remark}[Missing harmonic data]
A boundary integral over an empty boundary cannot recover a
nonzero global harmonic section. The component $\Pi u$ is
independent data. If a closed global problem is reconstructed from
piecewise Dirichlet problems, those problems must use the
restrictions of $f-\Pi f$, rather than $f$, and retain the global
normalization $u\perp\ker P$. A distributional identity
$P_yE_x=\delta_x\id$ for all $x$ cannot hold when the kernel is
nonzero: pairing with a nonzero harmonic section contradicts the
identity at a point where that section is nonzero. Shrinking a
boundary does not remove these compatibility conditions or provide
uniform bounds on singular kernels.
\end{remark}

\bibliographystyle{plainnat}\bibliography{references_A1}
\clearpage
\section*{Tool Use}
LaTeX and BibTeX were used for typesetting and bibliography processing,
and TikZ was used to prepare schematic figures. OpenAI's ChatGPT was
used during the development and preparation of this work to assist with
manuscript organisation, drafting and revision of text and LaTeX,
preparation of figure code, sourcing and organisation of references,
and interactive examination of mathematical arguments. The latter
included exploration and reformulation of arguments, proposed proof
steps, and identification of potential gaps. AI-assisted discussion and
checks do not constitute independent certification of mathematical
correctness. The author takes full responsibility for the final
manuscript, including all mathematical statements, proofs, references,
and conclusions.

\end{document}